\documentclass[11pt,reqno]{amsart}
\usepackage[T1]{fontenc}
\usepackage[utf8]{inputenc}
\usepackage{lmodern}
\usepackage[a4paper,margin=28mm]{geometry}
\usepackage{amsmath,amssymb,amsthm,mathtools}
\usepackage{microtype}
\usepackage{xcolor}
\usepackage{listings}
\usepackage[hidelinks]{hyperref}
\usepackage[nameinlink,noabbrev,capitalise]{cleveref}

\allowdisplaybreaks[1]
\newtheorem{theorem}{Theorem}[section]
\newtheorem{proposition}[theorem]{Proposition}
\newtheorem{lemma}[theorem]{Lemma}
\newtheorem{corollary}[theorem]{Corollary}
\theoremstyle{remark}
\newtheorem{remark}[theorem]{Remark}
\newcommand{\Q}{\mathbb{Q}}
\newcommand{\Z}{\mathbb{Z}}
\newcommand{\Fp}{\mathbb{F}_p}
\newcommand{\vp}{v_p}
\newcommand{\coeff}[2]{[#1^{#2}]}
\newcommand{\res}[1]{\langle #1\rangle}
\title[Counterexamples to Stirling valuation formula]{Counterexamples to valuation formulas for Stirling numbers of the first kind}
\author{Alessandro Gambini}

\hypersetup{
 pdftitle={Counterexamples to valuation formula for Stirling numbers of the first kind},
 pdfauthor={Alessandro Gambini},
 pdfsubject={Stirling numbers of the first kind and p-adic valuations},
 pdfkeywords={Stirling numbers, Bernoulli numbers, irregular primes, p-adic valuations, Hensel lifting},
 pdflang={en}}

\begin{document}
\begin{abstract}
For fixed $k\ge2$, we determine the $p$-adic valuation of the unsigned Stirling number of the first kind $s(N,N-k)$ whenever $v_p(N)$ is sufficiently large. Multiplying $N$ by $p$ then increases the valuation by one if $k$ is even and by two if $k$ is odd. The odd case proves a conjecture of Lengyel. Moreover, we give counterexamples to a conjectural formula of Hong and Qiu: for each integer $h\ge1$ we can choose $k$ so that the valuation at $N=a37^n$ exceeds the prediction by $h$ for all $1\le a\le36$ and all sufficiently large $n$.
\end{abstract}
\maketitle

\section{Introduction}

The unsigned Stirling number of the first kind $s(N,K)$ counts the permutations of $N$ elements with exactly $K$ cycles; equivalently, the $s(N,K)$ are the coefficients of the rising factorial in \eqref{eq:stirling-def} below. They are classical objects of enumerative combinatorics, and they are closely related to harmonic sums, since by \cite[Lemma 1.1]{LeonettiSanna}, \[s(N+1,r+1)=N!\sum_{1\le i_1<\dots<i_r\le N}\frac1{i_1\cdots i_r}.\]
As a simple instance of the cycle count, $s(N,N-1)=\binom{N}{2}$: a permutation with $N-1$ cycles exchanges two elements and fixes the rest. 

The $p$-adic valuations of Stirling numbers have been studied by many authors \cite{Adelberg,AdelbergLengyel,KomatsuYoung,Lengyel, LeonettiSanna,Miska,QiuHong,QiuLinChen}. For fixed $k\ge2$, we ask how the divisibility of $s(N,N-k)$ by powers of a prime $p$ changes when we multiply $N$ by $p$. We prove Lengyel's conjecture for odd $k$ and disprove a formulas of Hong and Qiu.

For a nonzero rational number $x$, let $v_p(x)$ be the unique integer $v$ such that $x=p^v b/c$ with integers $b,c$ prime to $p$, and set $v_p(0)=+\infty$.

\Cref{thm:eventual} gives an explicit bound $n_0(p,k)$; see \eqref{eq:threshold}. For every positive integer $a$ prime to $p$ and every $n\ge n_0(p,k)$,
\[
 v_p\bigl(s(ap^n,ap^n-k)\bigr)=
 \begin{cases}
 n+v_p\!\left(\dfrac{B_k}{k}\right), & k\ \text{even},\\[6pt]
 2n+v_p\!\left(\dfrac{kB_{k-1}}{2(k-1)}\right), & k\ \text{odd},
 \end{cases}
\]
where $B_j$ denotes the $j$th Bernoulli number.

Replacing $n$ by $n+1$ therefore adds one to the valuation for even $k$ and two for odd $k$ (\cref{cor:increment}). The odd case is Lengyel's conjecture \cite[Conjecture~3.1, (3.8)]{Lengyel}, including the requirement that the bound be independent of $a$. 
Earlier formulas cover $p=2$, $a=1$ \cite[Corollary~1.3]{QiuHong} and $p=3$, $a\in\{1,2\}$ \cite[Corollary~1.5]{QiuLinChen}. Explicit formulas for $v_p(s(N,K))$ are known in several ranges: Komatsu and Young \cite{KomatsuYoung} treat $N=rp^j+b$ with $0\le b<p^j$, and other approaches use congruences \cite{GuillotSegalat,LalchhuanglianaSingh} or higher-order Bernoulli numbers \cite{Adelberg,AdelbergLengyel}. A criterion of the same type as Lemma~3.1, for $p$-adic analytic functions, is given by Miska \cite{Miska}.

For fixed $k$, the values $s(N,N-k)$ agree with a polynomial in $N$. The nonzero term of lowest degree is linear for even $k$ and quadratic for odd $k\ge3$. Its coefficient follows from formulas of Bencherif and Garici \cite[Lemma~2.1 and (2.7)]{BG}. For large $n$, this term alone determines the valuation at $N=ap^n$.

Since $32\equiv284\pmod{36}$, the formula of Hong and Qiu \cite{HongQiu} predict the same valuation $n+v_{37}(B_{32})=n+1$ for both values of $k$. For $k=32$ and $N=23\cdot37$, an unexpected cancellation gives $v_{37}(s(851,819))=3$ instead of $2$. Section~\ref{sec:hensel} explains why this happens.
For $k=284$, the valuation is $n+2$ for every $1\le a\le36$ and every $n\ge3$ (\cref{thm:infinite}). For any integer $h\ge1$, we can choose $k\equiv32\pmod{36}$ so that the valuation is $n+1+h$ for all such $a$ and all sufficiently large $n$ (\cref{cor:unbounded}).

\section{The polynomial near the diagonal}

We use the generating function for unsigned Stirling numbers,
\begin{equation}\label{eq:stirling-def}
 x(x+1)\cdots(x+N-1)=\sum_{K=0}^{N}s(N,K)x^K.
\end{equation}
For fixed $k$, Gessel and Stanley \cite[Propositions~1.1--1.2]{GS} show that $s(N,N-k)$ is a polynomial in $N$. We need the coefficients of $N$ and $N^2$. Below, $O(X^j)$ denotes terms divisible by $X^j$.

\begin{lemma}\label[lemma]{lem:polynomial}
For each integer $k\ge1$ there is a polynomial $P_k(X)\in\Q[X]$ of degree $2k$ such that
\[
 P_k(N)=s(N,N-k)\qquad(N>k).
\]
Moreover, the polynomial $P_k(X)$ takes integer values for all integers $X\ge0$, vanishes at $0,1,\ldots,k$, and satisfies
\begin{equation}\label{eq:denominator}
 (2k)!P_k(X)\in\Z[X].
\end{equation}
For even $k\ge2$,
\begin{equation}\label{eq:even-leading}
 P_k(X)=-\frac{B_k}{k}X+O(X^2),
\end{equation}
whereas for odd $k\ge3$,
\begin{equation}\label{eq:odd-leading}
 P_k(X)=\frac{kB_{k-1}}{2(k-1)}X^2+O(X^3).
\end{equation}
\end{lemma}

\begin{proof}
Define the Bernoulli polynomials by
\[
 \frac{t e^{Xt}}{e^t-1}=\sum_{j\ge0}B_j(X)\frac{t^j}{j!}.
\]
Thus $B_j=B_j(0)$ and $B_1=-\tfrac12$. For $j\ge1$, put
\[
 S_j(X)=\frac{B_{j+1}(X)-B_{j+1}}{j+1}.
\]
Faulhaber's formula gives $S_j(N)=\sum_{i=0}^{N-1}i^j$ for $N\ge0$.
Write $[t^k]$ for the coefficient of $t^k$ and define
\begin{equation}\label{eq:formal}
 P_k(X)=\coeff{t}{k}\exp\left(
           \sum_{j=1}^{k}\frac{(-1)^{j-1}}{j}S_j(X)t^j\right).
\end{equation}
At $X=N$, the exponent agrees through degree $k$ in $t$ with
$\sum_{i=0}^{N-1}\log(1+it)$. Then, exponentiating, 
\begin{equation}\label{eq:product-coefficient}
 P_k(N)=\coeff{t}{k}\prod_{i=0}^{N-1}(1+it).
\end{equation}
This proves the interpolation formula, the integrality of the values and the zeros at $0,\ldots,k$. Since $\deg S_j=j+1\le2j$, the degree is at most $2k$. Only $S_1(X)^k/k!$ contributes in degree $2k$, with coefficient $1/(2^k k!)$. Let $\Delta f(X)=f(X+1)-f(X)$.
Expanding $P_k$ in the Newton basis $\binom{X}{j}$ gives
\[
 P_k(X)=\sum_{j=0}^{2k}\Delta^jP_k(0)\binom{X}{j},
 \qquad \Delta^jP_k(0)\in\Z.
\]
Multiplication by $(2k)!$ proves \eqref{eq:denominator}.

To find the term of lowest degree, we use the N\"orlund polynomials $B_j^{(X)}$, defined by
\[
\left(\frac{t}{e^t-1}\right)^X
       =\sum_{j\ge0}B_j^{(X)}\frac{t^j}{j!}.
\]
In the unsigned convention, \cite[(2.7)]{BG} gives the following identity for all integers $X>k$, hence for the polynomials themselves:
\begin{equation}\label{eq:norlund}
P_k(X)=(-1)^k\binom{X-1}{k}B_k^{(X)}
           =\prod_{i=1}^{k}(1-X/i)\,B_k^{(X)}.
\end{equation}
The product over $i$ has constant term $1$. Thus $P_k$ and $B_k^{(X)}$ have the same term of lowest degree. Bencherif and Garici \cite[Lemma~2.1]{BG} give its coefficient, using formulas of Liu and Srivastava \cite{LS}. This gives \eqref{eq:even-leading} and \eqref{eq:odd-leading}; the displayed coefficients are nonzero since the Bernoulli numbers of positive even index are nonzero.
\end{proof}

\begin{lemma}\label[lemma]{lem:quadratic}
For even $k\ge4$, put
\begin{equation}\label{eq:alpha-beta}
 \alpha_k=-\frac{B_k}{k},\qquad
 \beta_k=\frac12\sum_{i=1}^{k-1}
                         \frac{B_iB_{k-i}}{i(k-i)}.
\end{equation}
Then $P_k(X)=\alpha_kX+\beta_kX^2+O(X^3)$.
For every $k$ and every prime $p$ with $k\le p-2$, every coefficient of $P_k$ is $p$-integral, that is, has denominator prime to $p$.
\end{lemma}

\begin{proof}
The first two terms of $S_j(X)$ at $X=0$ are
\[
 S_j(X)=B_jX+\frac j2B_{j-1}X^2+O(X^3).
\]
In the exponent $E$ in \eqref{eq:formal}, the coefficient of $X$ is $L(t)=\sum_{j=1}^k(-1)^{j-1}B_jt^j/j$.
For even $k\ge4$, the coefficient of $X^2t^k$ in $E$ is $-B_{k-1}/2$, which vanishes because $k-1\ge3$ is odd. Since $E(0,t)=0$, only $E^2/2$ contributes to $X^2t^k$ in $\exp E$. Its contribution is $\tfrac12[t^k]L(t)^2=\beta_k$.

For the assertion about denominators, the recurrence
\begin{equation}\label{eq:Bernoulli-recurrence}
 B_0=1,\qquad
 B_j=-\frac1{j+1}\sum_{i=0}^{j-1}\binom{j+1}{i}B_i
 \quad(j\ge1)
\end{equation}
shows that $B_0,\ldots,B_k$ are $p$-integral when $k\le p-2$.
The constant $B_{j+1}$ cancels in $S_j$. The remaining divisors in \eqref{eq:formal} are $j$, $j+1$ and factorials up to $k!$, all prime to $p$.
\end{proof}

\section{\texorpdfstring{The valuation for large \(n\)}{The valuation for large n}}

We first give a sufficient condition for the term of lowest degree to determine the valuation.

\begin{lemma}\label[lemma]{lem:dominance}
Let $f(X)=cX^r+\sum_{j=r+1}^{d}c_jX^j\in\Q[X]$, with $c\ne0$, and let $n$ be a nonnegative integer.
Suppose that $\vp(c_j)\ge-D$ for every $j>r$. If $\vp(a)=0$ and $n>D+\vp(c)$, then
\[
 \vp(f(ap^n))=rn+\vp(c).
\]
\end{lemma}

\begin{proof}
The first term has valuation $rn+\vp(c)$. Every later term has valuation at least $(r+1)n-D$, which is strictly larger.
Hence, by the ultrametric inequality, $f(ap^n)$ has the valuation of its first term.
\end{proof}

\begin{theorem}\label[theorem]{thm:eventual}
Let $p$ be any prime and let $k\ge2$. Put $q=\lfloor k/(p-1)\rfloor$ and $D_p(k)=q+v_p(q!)-v_p(k!)$. Define
\begin{equation}\label{eq:rkck}
 (r_k,c_k)=
 \begin{cases}
  (1,-B_k/k),& k\ \text{even},\\
  (2,kB_{k-1}/(2(k-1))),& k\ \text{odd}.
 \end{cases}
\end{equation}
For integers $a,n\ge1$ with $p\nmid a$, one has
\begin{equation}\label{eq:eventual}
 \vp(s(ap^n,ap^n-k))=r_kn+\vp(c_k)
\end{equation}
whenever
\begin{equation}\label{eq:threshold}
 p^n>k,\qquad n>D_p(k)+\vp(c_k).
\end{equation}
In particular, the threshold can be chosen independently of~$a$.
\end{theorem}

\begin{proof}
Adelberg's denominator formula \cite[Corollary~3]{AdelbergDen}, also given in \cite[(2.4)--(2.5)]{BG}, shows that the common denominator of the coefficients of $B_k^{(X)}$ has $p$-valuation
\[
 v_p((pq)!)-v_p(k!)=q+v_p(q!)-v_p(k!)=D_p(k).
\]
For $p>k+1$ we have $q=0$, hence $D_p(k)=0$. If $p^n>k$, then $v_p(i)<n$ for $1\le i\le k$. Each factor $1-ap^n/i$ in \eqref{eq:norlund} is therefore $1$ modulo $p$. It follows that $P_k(ap^n)$ and $B_k^{(ap^n)}$ have the same valuation. The lowest term of $B_k^{(X)}$ is $c_kX^{r_k}$ by \cref{lem:polynomial} and \eqref{eq:norlund}. Apply \cref{lem:dominance} with $D=D_p(k)$.
\end{proof}

\begin{corollary}[Lengyel's conjecture]\label[corollary]{cor:increment}
For every fixed odd $k\ge3$ and every prime~$p$, there is an integer $n_0=n_0(p,k)$ such that, for all $a\ge1$ coprime to~$p$ and all $n\ge n_0$,
\[
 \vp(s(ap^{n+1},ap^{n+1}-k))
   =\vp(s(ap^n,ap^n-k))+2.
\]
For even $k\ge2$, the corresponding eventual increment is~$1$. \end{corollary}

\begin{proof}
Choose $n_0$ so that \eqref{eq:threshold} holds for $n=n_0$.
It then holds for all $n\ge n_0$. Subtract \eqref{eq:eventual} at $n$ from the same formula at $n+1$. The difference is $r_k$.
\end{proof}

Lengyel uses signed Stirling numbers. The factor $(-1)^{N-K}$ does not affect the valuation. The odd case proves the recurrence in \cite[Conjecture~3.1, (3.8)]{Lengyel}, restated in \cite[Conjecture~1.4]{QiuLinChen}. For even $k$, Lengyel \cite[Theorem~3.4]{Lengyel} proved the increment under his condition~(3.5). Lengyel expected this condition to hold for every even $k$, but it can fail even for $k=2$. Indeed,
\[
 P_2(X)=\frac{X(X-1)(X-2)(3X-1)}{24},
\]
so $v_p(s(ap^n,ap^n-2))=n$ for $p\ge5$, $p\nmid a$, $n\ge1$.
Condition (3.5) requires the valuation to be strictly less than $n$ at some sufficiently large $n$. Thus the condition can fail although the increment is still 1.

\begin{remark}\label[remark]{rem:better-threshold}
By \eqref{eq:denominator}, we can apply \cref{lem:dominance} directly to $P_k$ with $D=v_p((2k)!)$. This gives a simpler but weaker bound: since $q\le k$ and $q\le\lfloor 2k/p\rfloor$, we have $D_p(k)\le q\le v_p((2k)!)$. 
For $p=37$ and $k=284$, using $D_p(k)$ in place of $v_p((2k)!)$ lowers the bound from $n\ge18$ to $n\ge3$.

If the coefficients are known, one can also compare the terms directly. Write $P_k(X)=\sum_jd_jX^j$, so $d_{r_k}=c_k$.
For $p^n>k$, it suffices that
\[
 n>\max_{\substack{j>r_k,\\ d_j\ne0}}
                \frac{\vp(c_k)-\vp(d_j)}{j-r_k}.
\]
If $n$ equals this maximum, the lowest term may cancel with a higher one.
When $k\le p-2$, \cref{lem:quadratic} shows that $n>v_p(c_k)$ suffices.
\end{remark}

\section{Counterexamples to the Hong--Qiu formulas}\label{sec:counterexamples}

Hong and Qiu \cite[Conjecture~5.1(i)]{HongQiu} proposed a formula for $\vp(s(ap^n,ap^m-k))$, where $p$ is an odd prime, $1\le a\le p-1$, and $1\le m\le n$.
Our counterexamples arise in the case $m=n$.

Let $\res{k}$ be the least nonnegative residue of $k$ modulo $p-1$. We consider even $k$ with $\res{k}\ne0$. For positive integers $a,n,k$ satisfying
\begin{equation}\label{eq:admissible}
 1\le a\le p-1,\qquad
 2\le k\le ap^n-2,\qquad
 k\le a(p-1)p^{n-1}+1<ap^n,
\end{equation}
their formula, specialised to $m=n$ and even $k$, predicts 
\begin{equation}\label{eq:HQ}
 \vp(s(ap^n,ap^n-k))=n+\vp(B_{\res{k}}), 
\end{equation}
(note that $B_{2\lfloor\langle k\rangle/2\rfloor}=B_{\langle k\rangle}$, since $\langle k\rangle$ is even). Qiu, Lin and Chen prove the case $p=3$ of this conjecture \cite[Theorem~1.3]{QiuLinChen}. We show two ways in which \eqref{eq:HQ} fails for $p=37$.

\subsection{\texorpdfstring{Cancellation at \(n=1\)}{Cancellation at n = 1}}

\begin{proposition}\label[proposition]{prop:small}
For $p=37$, $a=23$, $n=m=1$ and $k=32$,
\[
 v_{37}(s(851,819))=3
 \quad\text{and}\quad
 1+v_{37}(B_{32})=2.
\]
Thus \eqref{eq:HQ} fails.
\end{proposition}

\begin{proof}
The index conditions hold because $1\le23\le36$, $2\le32\le849$, and $32\le829<851$. Moreover,
\[
 B_{32}=-\frac{7709321041217}{510},\qquad v_{37}(B_{32})=1,
\]
so \eqref{eq:HQ} predicts valuation~$2$.

To compute the Stirling number modulo $37^4$, let $e_r^{(j)}$ be the coefficient of $t^r$ in $\prod_{i=1}^j(1+it)$.
For $r\ge1$, multiplication by $1+jt$ gives
\begin{equation}\label{eq:elementary-recurrence}
 e_r^{(j)}=e_r^{(j-1)}+j e_{r-1}^{(j-1)},
 \qquad e_0^{(0)}=1,\quad e_r^{(0)}=0\ (r>0),
\end{equation}
where $e_0^{(j)}=1$ for all $j$. Taking $j=1,\ldots,850$ and retaining terms through degree $32$ gives
\begin{equation}\label{eq:certificate}
 \coeff{t}{32}\prod_{j=0}^{850}(1+jt)
          \equiv1114366=22\cdot37^3\pmod{37^4}.
\end{equation}
By \eqref{eq:product-coefficient} the coefficient on the left is $s(851,819)$. Since $37\nmid22$, \eqref{eq:certificate} shows that its valuation is exactly 3.
\end{proof}

The first two terms of $P_{32}$ explain the extra factor of $37$.
From \eqref{eq:alpha-beta} we obtain
\[
 \alpha_{32}/37\equiv36\pmod{37},\qquad
 \beta_{32}\equiv29\pmod{37}.
\]
Since $32\le 37-2$, \cref{lem:quadratic} shows that the coefficients of $P_{32}$ are 37-integral; hence terms of degree at least three in $P_{32}(37a)$ are divisible by $37^3$.
Hence
\begin{equation}\label{eq:quadratic37}
 P_{32}(37a)\equiv37^2(36a+29a^2)\pmod{37^3}.
\end{equation}
For $37\nmid a$, the sum of the linear and quadratic terms is divisible by $37^3$ exactly when $36+29a\equiv0\pmod{37}$, or $a\equiv23\pmod{37}$. This gives valuation $2$ for the other $35$ values of $a$ in $\{1,\ldots,36\}$.

\begin{remark}\label[remark]{rem:k32}
For $k=32$ the cancellation disappears when $n\ge2$.
The linear term has valuation $n+1$ and every higher term has valuation at least $2n$. Thus
\[
 v_{37}(s(a37^n,a37^n-32))=n+1
 \qquad(37\nmid a,\ a\ge1,\ n\ge2).
\]
\end{remark}

For a smaller example, take $(p,k)=(59,44)$, $a=2$, and $m=n=1$.
These parameters satisfy \eqref{eq:admissible}. Modulo $59$, \eqref{eq:alpha-beta} gives $\alpha_{44}/59\equiv36$ and $\beta_{44}\equiv41$. Since $36+2\cdot41=2\cdot59$, the linear and quadratic terms of $P_{44}(2\cdot59)$ cancel modulo $59^3$.
Recurrence \eqref{eq:elementary-recurrence} gives $s(118,74)\equiv-59^3\pmod{59^4}$. Thus $v_{59}(s(118,74))=3$, whereas \eqref{eq:HQ} predicts $1+v_{59}(B_{44})=2$.

\subsection{\texorpdfstring{Counterexamples for all large \(n\)}{Counterexamples for all large n}}

For even $k$, \cref{thm:eventual} gives the constant $v_p(B_k/k)$, while \eqref{eq:HQ} uses $v_p(B_{\res{k}})$.
The indices $32$ and $284$ are congruent modulo $36$, but $B_{284}/284$ has one more factor of $37$ than $B_{32}$.
This divisibility is known; see Johnson \cite{Johnson} and Kellner \cite[Table~A.4]{Kellner}.

\begin{theorem}\label[theorem]{thm:infinite}
For every positive integer $a$ prime to $37$ and every $n\ge3$,
\[
 v_{37}(s(a37^n,a37^n-284))=n+2.
\]
For $n=2$ and $1\le a\le36$, the valuation is $4$ if $a\ne18$ and $5$ if $a=18$. Thus $3$ is the least uniform threshold for the displayed formula. For all $1\le a\le36$ and all $n\ge2$, \eqref{eq:HQ} underestimates the valuation.
\end{theorem}

\begin{proof}
Take $p=37$. A computation with the recurrence \eqref{eq:Bernoulli-recurrence} gives
\begin{equation}\label{eq:B284}
 v_{37}(B_{32})=1,\qquad
 B_{284}\equiv26\cdot37^2\pmod{37^3}.
\end{equation}
Thus $v_p(B_{284}/284)=2$. In \cref{thm:eventual} we have $q=\lfloor284/36\rfloor=7$ and $v_p(284!)=7$, so $D_p(284)=0$.
The theorem now gives $n+2$ for all $n\ge3$.

At $n=2$ condition \eqref{eq:threshold} fails, so we need the quadratic term as well. Write
$B_{284}^{(X)}=b_1X+b_2X^2+\cdots$. Since $D_p(284)=0$, its coefficients are $p$-integral. By \eqref{eq:B284}, $b_1/p^2=-B_{284}/(284p^2)\equiv33\pmod p$.
At $X=p^2a$, the product in \eqref{eq:norlund} is $1$ modulo $p$.
It follows that
\[
 \frac{P_{284}(p^2a)}{p^4}\equiv33a+b_2a^2\pmod p.
\]
To find $b_2$ modulo $p$, take $a=1$.
Recurrence \eqref{eq:elementary-recurrence} gives $P_{284}(1369)\equiv25p^4\pmod{p^5}$, so $b_2\equiv25-33 \equiv29\pmod p$. For $1\le a\le36$, only $a=18$ satisfies $33+29a\equiv0\pmod p$. For this value the same recurrence gives
\[
 P_{284}(18p^2)=s(24642,24358)\equiv34p^5\pmod{p^6}.
\]
The valuation at $a=18$ is therefore $5$, so the formula $n+2$ cannot hold uniformly from $n=2$ onwards.

Since $284\equiv32\pmod{36}$, the right-hand side of \eqref{eq:HQ} is $n+v_{37}(B_{32})=n+1$.
For $1\le a\le36$ and $n\ge2$, we have $284\le36a37^{n-1}+1<a37^n$ and $284\le a37^n-2$.
Thus \eqref{eq:admissible} holds throughout this range.
\end{proof}

\begin{corollary}\label[corollary]{cor:general-obstruction}
Let $p$ be odd and $k\ge2$ even, with $\res{k}\ne0$. If
\[
 \vp(B_k/k)\ne\vp(B_{\res{k}}),
\]
then \eqref{eq:HQ} fails for every $1\le a\le p-1$ and all sufficiently large~$n$.
\end{corollary}

\begin{proof}
For fixed $k$, the inequalities \eqref{eq:admissible} hold for all $1\le a\le p-1$ once $n$ is large enough. By \cref{thm:eventual}, the difference between the actual and predicted valuations is then $v_p(B_k/k)-v_p(B_{\res{k}})$.
\end{proof}

Fix an even $k$ and let $\res{k}\ne0$. Kummer's congruence \cite[(1.3)]{Kellner} gives $B_k/k\equiv B_{\res{k}}/\res{k}\pmod p$.
If $p$ does not divide the numerator of $B_{\res{k}}$, both sides are $p$-adic units, since $2\le \res{k}\le p-3$. In this case \cref{thm:eventual} and \eqref{eq:HQ} both give $n$ for all sufficiently large $n$. Thus a discrepancy for all large $n$ requires an irregular pair $(p,\res{k})$.

\begin{corollary}\label[corollary]{cor:unbounded}
For every integer $h\ge1$ there is an even $k\equiv32\pmod{36}$ such that, for every $1\le a\le36$ and all sufficiently large $n$,
\[
 v_{37}\bigl(s(a37^n,a37^n-k)\bigr)=n+1+h.
\]
The threshold may depend on $k$ but is independent of $a$.
\end{corollary}

\begin{proof}
Put $p=37$ and $r=h+1$. We need an index $k\equiv32\pmod{36}$ with $v_p(B_k/k)=r$ exactly. Recurrence \eqref{eq:Bernoulli-recurrence} gives
\[
 \frac{1}{p}\left(\frac{B_{68}}{68}-\frac{B_{32}}{32}\right)
 \equiv21\pmod p .
\]
Since this residue is nonzero, Kellner's lifting theorem \cite[Theorem~3.1 and Table~A.4]{Kellner} gives an index $\ell_r\equiv32\pmod{36}$ with $v_p(B_{\ell_r}/\ell_r)\ge r$.
Consider the $37$ indices
\[
 k_t=\ell_r+t\cdot36p^{r-1},\qquad 0\le t\le36.
\]
By \cite[Proposition~2.7 and Theorem~3.1]{Kellner}, all $v_p(B_{k_t}/k_t)$ are at least $r$, and exactly one is at least $r+1$. Choose any of the other $36$ indices for $k$.
Then, for all sufficiently large $n$ \cref{thm:eventual} gives $n+r=n+1+h$ whereas \eqref{eq:HQ} gives $n+v_p(B_{32})=n+1$.
\end{proof}

\section{The exceptional residue and its Hensel lifts}\label{sec:hensel}

For $37\nmid a$, \eqref{eq:quadratic37} tells us when $37^3$ divides $s(37a,37a-32)$. To decide whether $37^4,37^5,\ldots$ also divide it, we lift the root $23$ modulo $37$.
The next theorem gives conditions under which the same argument works for other $p$ and $k$. We extend $v_p$ to $\mathbb Z_p$ by $v_p(x)=\sup\{j:\ x\equiv0 \pmod{p^j}\}$.

\begin{theorem}\label[theorem]{thm:hensel}
Let $p\ge7$ be prime and let $k$ be even, with $4\le k\le p-3$.
Suppose that
\begin{equation}\label{eq:hensel-hyp}
 \vp(B_k)=1,\qquad \vp(\beta_k)=0,
\end{equation}
where $\alpha_k$ and $\beta_k$ are defined in
\eqref{eq:alpha-beta}.
There exists a unique $\xi\in\Z_p^\times$ such that $P_k(p\xi)=0$. It satisfies
\begin{equation}\label{eq:root-residue}
 \xi\equiv-\frac{\alpha_k/p}{\beta_k}\pmod p.
\end{equation}
For every positive integer $a$,
\begin{equation}\label{eq:root-valuation}
 \vp(s(pa,pa-k))=2+\vp(a)+\vp(a-\xi).
\end{equation}
For $p\nmid a$ this reduces to $2+\vp(a-\xi)$.
\end{theorem}

\begin{proof}
Write $P_k(X)=\alpha_kX+\beta_kX^2+\sum_{j\ge3}c_jX^j$.
All the coefficients lie in $\Z_p$ by \cref{lem:quadratic}.
Since $p\nmid k$ and $v_p(B_k)=1$, we have $v_p(\alpha_k)=1$.
It follows that
\[
 G(X):=\frac{P_k(pX)}{p^2X}
      =\frac{\alpha_k}{p}+\beta_kX+
                         \sum_{j\ge3}p^{j-2}c_jX^{j-1}
\]
is a polynomial in $\Z_p[X]$. Modulo $p$ only $\alpha_k/p+\beta_kX$ remains. Both coefficients are units, so there is just one root modulo $p$, and it is simple and nonzero.
Hensel's lemma gives a unique root $\xi\in\Z_p$ of $G$, with residue \eqref{eq:root-residue}.
Dividing $G$ by $X-\xi$ gives a polynomial $U\in\Z_p[X]$ such that
\begin{equation}\label{eq:factorisation}
 P_k(pX)=p^2X(X-\xi)U(X).
\end{equation}
Reducing $G(X)=(X-\xi)U(X)$ modulo $p$ and cancelling $X-\xi$ in $\Fp[X]$ gives $U(X)\equiv\beta_k\pmod p$.
Thus $U(a)$ is a unit for every $a\in\Z_p$. Since $pa>k$ for every positive integer $a$, taking valuations in \eqref{eq:factorisation} gives \eqref{eq:root-valuation}.
\end{proof}

\begin{corollary}\label[corollary]{cor:large-valuations}
Under the hypotheses of \cref{thm:hensel}, for each integer $r\ge0$ there are infinitely many positive integers $a$ coprime to~$p$ such that
\[
 \vp(s(pa,pa-k))=2+r.
\]
Among positive integers prime to $p$, equality holds precisely when $a\equiv\xi\pmod{p^r}$ and $a\not\equiv\xi\pmod{p^{r+1}}$.
\end{corollary}

\begin{proof}
For $r\ge1$, choose the first $r$ base-$p$ digits to agree with those of~$\xi$, and the next digit to differ. For $r=0$, choose a nonzero residue modulo~$p$ different from that of~$\xi$.
Either choice fixes a residue class modulo $p^{r+1}$ containing infinitely many positive integers. The equivalence follows from
\eqref{eq:root-valuation}.
\end{proof}

For $(p,k)=(37,32)$, the coefficients in \eqref{eq:quadratic37} satisfy \eqref{eq:hensel-hyp}.
Lifting the root $23$ gives
\begin{equation}\label{eq:root-digits}
 \xi\mathrel{\equiv}23+15\cdot37+33\cdot37^2+4\cdot37^3\pmod{37^4}.
\end{equation}
The integer $23$ agrees with $\xi$ in exactly the first digit; $578=23+15\cdot37$ in exactly the first two digits. Thus
\[
 v_{37}(s(851,819))=3,\qquad
 v_{37}(s(21386,21354))=4.
\]
Only the first example lies in Hong and Qiu's range $1\le a\le36$. In \cref{cor:unbounded} we stayed in that range and varied $k$. Here we keep $k=32$ and vary $a$.

\section{Scope of the formulas}

The bound in \cref{thm:eventual} depends on $k$.
It does not give a formula for all $k$ in \eqref{eq:admissible} at a given $n$. For $p=2$ and $p=3$, the results of \cite{QiuHong,QiuLinChen} do cover ranges of $k$ that grow with $n$.

Fixing $k$ is also different from fixing the number of cycles.
Recall the identity \cite[Lemma~1.1]{LeonettiSanna}
\[
s(N+1,r+1)=N!\sum_{1\le i_1<\cdots<i_r\le N}
                         \frac{1}{i_1\cdots i_r}.
\]
For $r=1$ the sum is the $N$th harmonic number; see \cite{CCG,CDF} for related divisibility questions. Our theorem applies when $N+1=ap^n$ and $r=N-k$. In that case the valuation of the sum is $r_k n+v_p(c_k)-v_p(N!)$ under
\eqref{eq:threshold}.

The hypothesis $N=rp^j+b$ of Komatsu and Young \cite{KomatsuYoung} fails for large $N$ when $N-r=k>0$ is fixed.

For small $n$ we can at least locate the classes where cancellation occurs. Write $P_k(X)=\sum_jd_jX^j$ and put $\mu=\min_j\{v_p(d_j)+jn\}$. For $p\nmid a$ and $ap^n>k$, the valuation exceeds $\mu$ exactly when $a\bmod p$ is a root of the reduction of $p^{-\mu}P_k(p^nX)$ modulo $p$.
In \cref{thm:hensel} there is only one nonzero root, and it is simple. A further question is how to determine the valuation when such a root is multiple.

\appendix
\section{Checking the numerical examples}\label{app:certificates}

The following Python code implements \eqref{eq:elementary-recurrence} modulo $M$. The inner loop runs downwards so that both entries on the right still come from step $j-1$.
\begin{lstlisting}[basicstyle=\small\ttfamily]
def coeff(N, k, M):
    e = [1] + [0]*k
    for j in range(1, N):
        for r in range(min(j, k), 0, -1):
            e[r] = (e[r] + j*e[r-1]) % M
    return e[k]

assert coeff(851,    32, 37**4) == 22*37**3
assert coeff(1369,  284, 37**5) == 25*37**4
assert coeff(24642, 284, 37**6) == 34*37**5
assert coeff(21386,  32, 37**5) ==  4*37**4
\end{lstlisting}

To check \eqref{eq:B284}, compute the Bernoulli numbers by \eqref{eq:Bernoulli-recurrence} as rational numbers. Only then reduce $B_{284}$ modulo $37^3$. Its denominator is $30$, which is invertible modulo $37^3$.
\begin{lstlisting}[language=Python]
from fractions import Fraction
from math import comb
B = [Fraction(1)]
for j in range(1, 285):
    B.append(-sum(comb(j+1, i)*B[i]
                  for i in range(j)) / (j+1))
b = B[284]
M = 37**3
assert b.denominator == 30
assert (b.numerator*pow(b.denominator, -1, M)) % M \
       == 26*37**2
\end{lstlisting}

To check the digits in \eqref{eq:root-digits}, compute the integer values of $P_{32}$ at $0,\ldots,64$ by \eqref{eq:product-coefficient}. Since its degree is $64$, the
Newton expansion in the proof of \cref{lem:polynomial} recovers all its coefficients. Writing $P_{32}(X)=\sum_jc_jX^j$ gives
\begin{equation}\label{eq:coefficient-certificate}
 \frac{c_1}{37}\equiv295\pmod{37^2},\qquad
 c_2\equiv1028\pmod{37^2},\qquad
 c_3\equiv16\pmod{37}.
\end{equation}
These three coefficients suffice to check the first counterexample:
\[
 \frac{P_{32}(37a)}{37^2}
       \equiv295a+1028a^2+37\cdot16a^3\pmod{37^2}.
\]
At $a=23$ the residue is $814=22\cdot37$, recovering \eqref{eq:certificate}.

For the remaining digits, set $G(X)=P_{32}(37X)/(37^2X)$ and start with $x_1=23$. Since $G'(X)\equiv29\pmod{37}$, the next digit $d_j\in\{0,\ldots,36\}$ and the next approximation $x_{j+1}$ are given by
\[
 d_j\equiv-29^{-1}G(x_j)/37^j\pmod{37},
 \qquad x_{j+1}=x_j+d_j37^j.
\]
This gives $(d_1,d_2,d_3)=(15,33,4)$.
The script \texttt{verify\_stirling\_37.py} also checks the valuation for each $1\le a\le36$ at $(k,n)=(32,1)$ and $(284,2)$.

\section*{Computational assistance}
OpenAI’s ChatGPT was used for preparation of verification code. The exact algorithms used for the numerical certificates are described in Appendix A and supplied with the manuscript.

\begin{tabular}{l}
\\
Alessandro Gambini\\ Dipartimento di Matematica\\ Università degli Studi di Bologna\\  Piazza di Porta San Donato, 5\\ 40126 Bologna, Italy\\ email (AG): \texttt{a.gambini@unibo.it} 
\end{tabular}

\end{document}